\documentclass[11pt,letterpaper]{article}
\usepackage[T1]{fontenc}
\usepackage{lmodern}
\usepackage[margin=1.08in]{geometry}
\usepackage{amsmath,amssymb,amsthm,mathtools,microtype}
\usepackage[hidelinks]{hyperref}
\allowdisplaybreaks[2]
\newtheorem{theorem}{Theorem}[section]
\newtheorem{proposition}[theorem]{Proposition}
\newtheorem{lemma}[theorem]{Lemma}
\newtheorem{corollary}[theorem]{Corollary}
\theoremstyle{remark}

\newcommand{\C}{\mathbb C}
\newcommand{\Z}{\mathbb Z}
\newcommand{\N}{\mathbb N}
\newcommand{\D}{\mathbb D}
\newcommand{\Pp}{\mathbb P}
\newcommand{\E}{\mathbb E}
\newcommand{\one}{\mathbf 1}
\newcommand{\pc}{p_{\mathrm c}}
\newcommand{\eps}{\varepsilon}
\newcommand{\CLE}{\mathrm{CLE}}
\newcommand{\CR}{\operatorname{CR}}

\newcommand{\diam}{\operatorname{diam}}
\newcommand{\dist}{\operatorname{dist}}

\newcommand{\depth}{\operatorname{depth}}
\newcommand{\calL}{\mathcal L}
\newcommand{\calT}{\mathcal T}
\newcommand{\calA}{\mathcal A}
\newcommand{\cl}{\overline}
\title{Mixing-rate and thermal exponents\\for planar random-cluster models}
\author{Yan Ru Pei\\\texttt{yanrpei@gmail.com}}
\date{}
\hypersetup{pdftitle={Mixing-rate and thermal exponents for planar random-cluster models},pdfauthor={Yan Ru Pei}}
\begin{document}
\maketitle
\begin{abstract}
For the critical square-lattice random-cluster model with cluster weight
$1<q<4$, we derive the mixing-rate exponent $\iota=3\kappa/8-1$ from
whole-plane convergence of the interface loops to nested $\CLE_\kappa$,
where $\sqrt q=-2\cos(4\pi/\kappa)$. The estimate is uniform over the
inner scale. The scaling relations then give the correlation-length
exponent $\nu=8/[3(8-\kappa)]$ and, for $2<q<4$, the specific-heat
exponent $\alpha=2-2\nu$; in particular, $\nu=5/6$ and $\alpha=1/3$
for the three-state Potts model. Combined with the one-arm exponent,
this gives the order-parameter, susceptibility and magnetic-field
exponents. We also obtain lower bounds for every alternating multi-arm
probability from chordal interface convergence. The mixing-rate argument uses the loop-parity
estimate of Liu, Wu and Zhuang in a random domain enclosed by a
macroscopic interface. A boundary-condition comparison transfers the
result to deterministic boxes. Stability of nesting order and
self-duality identify the continuum parity difference, so convergence
with free boundary conditions in a fixed domain is unnecessary.
\end{abstract}
\section{Introduction and results}\label{sec:intro}

In planar random-cluster models, changing boundary conditions can affect
an edge far from the boundary. The decay of this influence, called the
mixing rate, controls the response to a change in temperature. Its
critical exponent therefore determines the correlation length and the
specific heat through the scaling relations of Duminil-Copin and
Manolescu~\cite{duminil-copin-manolescu-2022}. We identify this exponent
using the whole-plane interface limit and a comparison between random
and deterministic domains.

Fix $q\in(1,4)$ and write
\begin{equation}\label{eq:parameters}
 \pc=\frac{\sqrt q}{1+\sqrt q},\qquad
 \kappa=\frac{4\pi}{\arccos(-\sqrt q/2)}\in(4,6),\qquad
 \iota_\kappa=\frac{3\kappa}{8}-1.
\end{equation}
For a finite graph $G\subset\Z^2$, let $\phi^\xi_{G,p}$ be the
random-cluster measure with edge parameter $p$, cluster weight $q$ and
boundary condition $\xi$. Thus its weight is proportional to
$p^{o(\omega)}(1-p)^{|E(G)|-o(\omega)}q^{k_\xi(\omega)}$, where
$k_\xi$ counts clusters after the boundary identifications. Superscripts
$0$ and $1$ denote free and wired boundary conditions. We omit $p$ at
$p=\pc$, and write $\phi$ for the unique critical plane measure.
Uniqueness, self-duality and absence of infinite primal and dual
clusters hold in this range~\cite{dst-2017,duminil-copin-manolescu-2022}.

Let $\Lambda_r=[-r,r]^2\cap\Z^2$, with its induced edges, and let
$\mathcal C(\Lambda_r)$ be its left-to-right open crossing event.
For a fixed edge $e$ incident to the origin, define
\begin{align}\label{eq:mixing}
 \Delta(R)&=\phi^1_{\Lambda_R}[\omega_e]
              -\phi^0_{\Lambda_R}[\omega_e],\\
 \Delta(r,R)&=\phi^1_{\Lambda_R}[\mathcal C(\Lambda_r)]
              -\phi^0_{\Lambda_R}[\mathcal C(\Lambda_r)].\nonumber
\end{align}
Comparisons $\asymp$ below have positive constants depending on $q$
and any explicitly fixed annulus width, but not on the radii.

\begin{theorem}[Mixing-rate exponent]\label{thm:mixing}
For every $q\in(1,4)$ there are $\eps_0>0$ and $0<c<C<\infty$ such
that, for every $0<\eps<\eps_0$,
\begin{equation}\label{eq:fixed-ratio}
 c\eps^{\iota_\kappa}
 \le\liminf_{R\to\infty}\Delta(\eps R,R)
 \le\limsup_{R\to\infty}\Delta(\eps R,R)
 \le C\eps^{\iota_\kappa}.
\end{equation}
Consequently,
\begin{equation}\label{eq:uniform-exponent}
 \Delta(r,R)=(r/R)^{\iota_\kappa+o(1)}
 \quad\text{as }R/r\to\infty,\quad\text{uniformly in }r\ge1,
 \qquad
 \Delta(R)=R^{-\iota_\kappa+o(1)}.
\end{equation}
\end{theorem}

The proof uses whole-plane loop convergence from
\cite[Theorem 1.1(ii)]{openai-2026-223f}, in its partial-bijection
matching topology. The limit is the standard nested whole-plane
$\CLE_\kappa$; its identification with the large-domain limit of
Miller, Watson and Wilson is given in
\cite[p.~94]{openai-2026-223f}. This input is stated precisely in
Appendix~\ref{app:topology}, together with the metric and measurability
facts needed to pass our observables to the limit.

Let $\xi(p)$ be the correlation length and $f(p)$ the free energy in
the conventions of~\cite{duminil-copin-manolescu-2022}. In particular,
the normalization of $f''$ is the one used in their specific-heat
scaling relation; a smooth change from $p$ to inverse temperature
does not change the exponents below.

\begin{corollary}[Thermal exponents]\label{cor:thermal}
For $1<q<4$, on both sides of $\pc$,
\begin{equation}\label{eq:nu}
 \xi(p)=|p-\pc|^{-\nu+o(1)},\qquad
 \nu=\frac1{2-\iota_\kappa}=\frac8{3(8-\kappa)}.
\end{equation}
For $2<q<4$,
\begin{equation}\label{eq:alpha}
 f''(p)=|p-\pc|^{-\alpha+o(1)},\qquad
 \alpha=2-2\nu.
\end{equation}
For $1<q<2$, $f''(p)$ stays bounded as $p\to\pc$.
At $q=3$, $\kappa=24/5$, $\iota_\kappa=4/5$, $\nu=5/6$ and
$\alpha=1/3$.
\end{corollary}

Write $\pi_1(R)=\phi[0\leftrightarrow\partial\Lambda_R]$. We use
the following one-arm result as a separate input:
\begin{equation}\label{eq:one-arm}
 \pi_1(R)=R^{-x_1+o(1)},\qquad
 x_1=\frac{(8-\kappa)(3\kappa-8)}{32\kappa}.
\end{equation}
It follows from the stronger constant-factor comparison in
\cite[Lemma 5.4]{openai-2026-223b}. That statement concerns actual
connections in the point's own colour in the plane, with a fixed
bounded microscopic inner scale. Translation, finite energy and
fixed-scale extension compare that convention with a specified
primal vertex; Euclidean balls and square boxes differ by fixed
factors in radius. These changes do not alter~\eqref{eq:one-arm}.

Let $\theta(p)=\phi_p[0\leftrightarrow\infty]$ and let
$\chi(p)$ be the finite-cluster susceptibility. Let
$\theta(\pc,h)$ denote the probability that the origin connects to
the ghost vertex in the random-cluster representation with a positive
field $h$. Denote its critical exponent by $\delta_{\rm mag}$ to
distinguish it from the fixed annulus width.

\begin{corollary}[Order parameter, susceptibility and field]\label{cor:magnetic}
For $1<q<4$, with $x_1$ from~\eqref{eq:one-arm},
\begin{align}\label{eq:magnetic-exponents}
 \theta(p)&=(p-\pc)^{\beta+o(1)}\quad(p\downarrow\pc),
 &\beta&=\nu x_1=\frac{3\kappa-8}{12\kappa},\nonumber\\
 \chi(p)&=|p-\pc|^{-\gamma+o(1)}\quad(p\to\pc),
 &\gamma&=(2-2x_1)\nu,\\
 \phi[0\leftrightarrow z]&=|z|^{-\eta+o(1)}\quad(|z|\to\infty),
 &\eta&=2x_1,\nonumber\\
 \theta(\pc,h)&=h^{1/\delta_{\rm mag}+o(1)}\quad(h\downarrow0),
 &\delta_{\rm mag}&=\frac{2-x_1}{x_1}.\nonumber
\end{align}
In particular, for the three-state Potts model,
\[
 (\nu,\alpha,\beta,\gamma,\delta_{\rm mag},\eta)
 =\left(\frac56,\frac13,\frac19,\frac{13}9,14,\frac4{15}\right).
\]
\end{corollary}

The formula for $\iota$ and its thermal consequences were obtained
conditionally by Liu, Wu and Zhuang
\cite[Theorems 1.1 and 1.8, Corollary 1.2]{lwz-2025}, assuming their
Conjecture 3.1: convergence in Jordan domains with free boundary
conditions. Their unconditional continuum parity estimate is a central
input here. Our contribution is to derive the same lattice exponent
from the whole-plane law. The distinction matters because a plane
limit alone does not identify the conditional law in a fixed domain.
At $q=2$ the exponents are classical; $q=4$ is covered by
\cite{cdh-2026} and is not included in our argument. Boundedness for
$q<2$ does not identify a singular specific-heat exponent.

\subsection{A companion arm bound}

For a fixed integer $j\ge1$, let $A_{2j}(r,R)$ be the event of
$2j$ disjoint paths from $\partial\Lambda_r$ to
$\partial\Lambda_R$, alternating between primal open and dual open
in counterclockwise order, and write
$\pi_{2j}(r,R)=\phi[A_{2j}(r,R)]$.
Let $r_j$ be a microscopic threshold above which these events are
nonempty, as in~\cite[Section 6]{dmt-2021}. Radii are rounded by
flooring the inner radius and taking the ceiling of the outer one.
Fixed edge layers are absorbed in the buffers below. All constants
may depend on $q,j$, which remain fixed.

\begin{theorem}[Alternating-arm lower bound]\label{thm:arms}
For every $1<q<4$ and integer $j\ge1$, put
\[
 \alpha_{2j}=\frac{16j^2-(\kappa-4)^2}{8\kappa}.
\]
Then, uniformly for $r\ge r_j$ as $R/r\to\infty$,
\begin{equation}\label{eq:arm-lower}
 \pi_{2j}(r,R)\ge(r/R)^{\alpha_{2j}+o(1)}.
\end{equation}
Equivalently, for every $u>0$ there is $L_u<\infty$ such that
$\pi_{2j}(r,R)\ge(r/R)^{\alpha_{2j}+u}$ whenever
$r\ge r_j$ and $R/r\ge L_u$.
For $q=3$, $\alpha_{2j}=(25j^2-1)/60$.
\end{theorem}

The proof of Theorem~\ref{thm:arms} is in Section~\ref{sec:arms}. It uses
chordal interface convergence and the lower SLE estimate of
\cite[Proposition 3(20)]{wu-2018}. The two-arm exponent is already
given in~\cite[Lemma 5.5]{openai-2026-223b}; no matching upper bound
for $j\ge2$ is asserted here.

\subsection{The comparison behind the proof}

For a fixed small $\delta>0$, let $A(r;\delta)$ be the event that the
annulus $\Lambda_{(1+\delta)r}\setminus\Lambda_r$ contains a primal
open circuit surrounding a dual open circuit, both surrounding the
origin. This event is not increasing in the edge configuration, but
its probability is increasing in the boundary condition. Liu, Wu and
Zhuang show that
\begin{equation}\label{eq:LWZ-box}
 \phi^1_{\Lambda_R}[A(r;\delta)]-
 \phi^0_{\Lambda_R}[A(r;\delta)]\asymp\Delta(r,R),
 \qquad 1000/\delta\le8r<R.
\end{equation}
We prove the needed boundary-condition monotonicity on arbitrary
finite graphs, which lets us use~\eqref{eq:LWZ-box} around a random
enclosing interface.

Let $L_R$ be the outermost loop around the origin contained in
$\Lambda_R$. Restrict to the event $G_R$ that $L_R$ lies outside
$\Lambda_{R/2+2}$. Its inner side has a type $T$: primal ($P$) or
dual ($D$). Revealing $L_R$ and its exterior leaves exactly wired or
free random-cluster measure in its interior graph. Hence
\begin{equation}\label{eq:roadmap-sandwich}
 c\Delta(\eps R,R)\le X_R(\eps)
 \le C\Delta(\eps R,R/2),
\end{equation}
where
\[
 X_R(\eps)=\phi[A(\eps R;\delta)\mid T=P,G_R]
              -\phi[A(\eps R;\delta)\mid T=D,G_R].
\]
In the loop limit, the two terms correspond to the existence of an
odd-depth or even-depth loop in a small annulus. Self-duality makes
the enclosing type asymptotically fair for these events. If $O,E,G$
are their continuum counterparts, then
\begin{equation}\label{eq:roadmap-limit}
 X_R(\eps)\longrightarrow
 \frac{\Pp(O)-\Pp(E)}{\Pp(G)}\asymp\eps^{\iota_\kappa}.
\end{equation}
This is the decisive reduction. The random-domain comparison is proved
in Section~\ref{sec:random}; Section~\ref{sec:stability} handles the
stability of loop order, which is essential for parity;
Section~\ref{sec:parity} proves~\eqref{eq:roadmap-limit} from the
continuum estimate. Quasi-multiplicativity and the scaling relations
finish the proof in Section~\ref{sec:exponents}.

\section{A random enclosing loop and the box comparison}\label{sec:random}

The purpose of the enclosing loop is to produce exact free or wired
boundary conditions while retaining an observable of the plane loop
collection. We first fix the geometric conventions that make this
conditioning precise.

\subsection{Loops, their types and their order}

A loop is an unrooted, unoriented continuous curve. It surrounds $z$
if it avoids $z$ and has nonzero winding number about $z$. The component
of $\C\setminus\gamma$ containing $z$ is denoted $D^z_\gamma$, or
$D_\gamma$ when $z=0$. For a surrounding loop this component is bounded
and simply connected. For two such loops write
$\gamma\prec_z\gamma'$ if $D^z_\gamma\subsetneq D^z_{\gamma'}$;
write $\prec$ at the origin. Put
\[
 M_z(\gamma)=\max_{w\in\gamma}|w-z|_\infty,
 \qquad m_z(\gamma)=\min_{w\in\gamma}|w-z|_\infty,
 \qquad Q_s=(-s,s)^2.
\]
We omit the subscript $z=0$. We repeatedly use the following elementary
fact: if $\lambda,\gamma$ surround zero and $\lambda\subset D_\gamma$,
then $\lambda\prec\gamma$. Indeed, $\C\setminus D_\gamma$ is connected,
unbounded and disjoint from $\lambda$, so $D_\lambda\subset D_\gamma$.
The inclusion is strict because
$\partial D_\lambda\subset\lambda\subset D_\gamma$, whereas
$\partial D_\gamma\ne\varnothing$.

Draw the medial interfaces using the separated tile convention of
\cite[pp.~4, 85]{openai-2026-223f}. They are simple, pairwise disjoint
closed curves, avoiding primal and dual vertices and all open primal
and dual edges. The drawing can be chosen within $1/100$ of the
straight medial drawing in lattice units. Each loop borders a single
primal cluster on one side and a single dual cluster on the other;
every loop point lies within distance one of a vertex of each cluster.
The joining segment crosses no open edge of the opposite colour.
The loop has type $P$ if its inner cluster is primal, and type $D$
if its inner cluster is dual. Loops surrounding a point are totally
ordered Jordan curves, and their types alternate
\cite[Section 2.1]{lwz-2025}. Both $m_z$ and $M_z$ are nondecreasing
along this order.

A discrete loop is \emph{contained in} $\Lambda_s$ if every medial
midpoint it visits belongs to an edge of $\Lambda_s$. Then
\begin{equation}\label{eq:containment}
 \{M(\ell)<s-1\}\subset
 \{\ell\text{ contained in }\Lambda_s\}\subset
 \{M(\ell)<s+1\}.
\end{equation}
Containment is inherited by deeper loops. Let $L_R$ be the maximal
loop surrounding zero contained in $\Lambda_R$, when it exists, let
$T$ be its type, and set
\[
 G_R=\{L_R\text{ exists},\ m(L_R)>R/2+2\}.
\]
For a specified loop $\ell$, let $G_\ell$ be the graph of edges strictly
inside $\ell$ whose midpoints are not visited by $\ell$. On $G_R$,
\begin{equation}\label{eq:graph-inclusions}
 \Lambda_{R/2}\subset G_{L_R}\subset\Lambda_R
 \quad\text{as edge sets}.
\end{equation}
For the first inclusion, all edges of $\Lambda_{R/2}$ lie in the
inner box bounded by $\ell$, with a margin of two. For the second,
an interior edge has both endpoints of sup norm less than
$M(\ell)<R+1$, hence belongs to the induced lattice box.

Fix $0<\delta<1/2$. Harmless lattice rounding in $A(r;\delta)$ is
handled as follows: circuit vertices have sup norm in
$[r-1,(1+\delta)r+1]$, and circuits with all vertices in
$[r+1,(1+\delta)r-1]$ qualify. These two properties suffice below.

\begin{lemma}[Circuit and loop events]\label{lem:circuits}
For $r\ge4$, let
\[
 A^\pm(r)=\{\exists\text{ type-}D\text{ loop }\ell\text{ surrounding }0:
 r\mp2<m(\ell),\ M(\ell)<(1+\delta)r\pm2\}.
\]
Then $A^-(r)\subset A(r;\delta)\subset A^+(r)$.
\end{lemma}

\begin{proof}
Suppose $A^-(r)$ holds. The primal vertices adjacent to its loop
$\ell$, listed around the loop, form a closed open walk $W$ within
distance one of $\ell$. Since $m(\ell)>2$, the walks have the same
nonzero winding about zero. Decomposing $W$ into simple cycles gives
a primal open circuit with nonzero winding. The same construction on
the inner side gives a dual open circuit. Every vertex of both
circuits has sup norm between $m(\ell)-1$ and $M(\ell)+1$, hence lies
in the required annulus. The primal circuit is outside $\ell$ and the
dual circuit inside it, so they have the required nesting.

Conversely, let $\eta,\widetilde\eta$ be primal and dual circuits
witnessing $A$. The dual cluster $C^*$ containing
$\widetilde\eta$ is confined inside $\eta$. Its outer boundary is a
type-$D$ loop $\ell$ surrounding zero. It cannot cross $\eta$, and
its adjacency to $C^*$ puts it inside $\eta$. The box of radius
$m(\widetilde\eta)$ lies inside $\widetilde\eta$ and hence inside
$\ell$. Therefore
$M(\ell)\le(1+\delta)r+1$ and $m(\ell)\ge r-1$, which imply $A^+(r)$.
\end{proof}

\begin{lemma}[Boundary-condition monotonicity]\label{lem:bc}
If $G$ contains the annulus supporting $A(r;\delta)$ and
$\xi\le\xi'$ are boundary conditions on $G$, then
\[
 \phi^\xi_G[A(r;\delta)]\le\phi^{\xi'}_G[A(r;\delta)].
\]
\end{lemma}

\begin{proof}
This is the outermost-circuit argument of
\cite[p.~10]{lwz-2025}, written for arbitrary $G$. Let $\eta(\omega)$
be the outermost primal open circuit surrounding zero in the annulus,
or $\varnothing$ if none exists. The event $\{\eta=\lambda\}$ is
measurable on and outside $\lambda$. Conditional on it, the law in
the circuit interior $D(\lambda)$ is wired. Write $E_\lambda$ for
the existence of a surrounding dual circuit in
$D(\lambda)\setminus\Lambda_r$, and put
$g(\lambda)=\phi^1_{D(\lambda)}[E_\lambda]$, $g(\varnothing)=0$.
Then $\phi^\xi_G[A]=\phi^\xi_G[g(\eta)]$.

If $\lambda'$ is outside $\lambda$, then $E_\lambda\subset E_{\lambda'}$.
The domain Markov property gives an induced boundary condition
$\zeta\le1$ on $D(\lambda)$, and $E_\lambda$ is decreasing. Thus
\[
 g(\lambda')\ge
 \phi^1_{D(\lambda')}[E_\lambda]
 =\phi^1_{D(\lambda')}[\phi^\zeta_{D(\lambda)}[E_\lambda]]
 \ge g(\lambda).
\]
Opening edges can only move the outermost circuit outwards. Hence
$g(\eta(\omega))$ is increasing in $\omega$, and the usual stochastic
ordering in the boundary condition proves the claim.
\end{proof}

\begin{lemma}[Conditioning at the enclosing loop]\label{lem:domain}
Conditional on $\{L_R=\ell,T=t\}$ and all edges outside $\ell$ or
with midpoint on $\ell$, the configuration on $G_\ell$ has law
$\phi^1_{G_\ell}$ for $t=P$ and $\phi^0_{G_\ell}$ for $t=D$.
Its interior loops are precisely the plane loops strictly inside $\ell$.
\end{lemma}

\begin{proof}
The pairings at the midpoints visited by $\ell$ determine whether it
is an interface and determine its type. Any loop outside it uses only
midpoints on or outside it. Consequently the condition that no larger
surrounding loop is contained in $\Lambda_R$ is measurable in the
revealed edges. The domain Markov property gives random-cluster
measure on $G_\ell$ with the induced boundary condition.

For type $P$, consecutive inner-side primal vertices are joined by
revealed open edges along the interface: at an open edge the strand
keeps its dual face and passes between the two primal endpoints.
All inner boundary vertices are therefore wired together. Every
vertex incident to an edge outside $G_\ell$ is such a vertex, so
the induced boundary condition is wired. For type $D$, each edge
from the interior to its complement has midpoint on $\ell$ and is
closed, being dual to an edge in the inner dual boundary walk, or
crossing the interface. There are no exterior identifications, so
the boundary condition is free. The remaining medial pairings give
exactly the loops strictly inside $\ell$.
\end{proof}

\begin{proposition}[Comparison with boxes]\label{prop:sandwich}
Let $0<\eps<1/40$, $r=\eps R$, and $R\ge1000/(\delta\eps)$.
Whenever both conditioning events have positive probability,
\begin{align}\label{eq:sandwich}
 c\widetilde c\Delta(\eps R,R)
 &\le \phi^1_{\Lambda_R}[A]-\phi^0_{\Lambda_R}[A]
 \le X_R(\eps)\nonumber\\
 &\le\phi^1_{\Lambda_{R/2}}[A]-\phi^0_{\Lambda_{R/2}}[A]
 \le C\Delta(\eps R,R/2),
\end{align}
where $A=A(\eps R;\delta)$ and $\widetilde c>0$ depends only on
$q,\delta$. Moreover,
\begin{equation}\label{eq:free-sandwich}
 \phi^0_{\Lambda_{R/2}}[A]
 \le\phi[A\mid T=D,G_R]\le\phi^0_{\Lambda_R}[A].
\end{equation}
\end{proposition}

\begin{proof}
On $G_R$, the observable $A$ is supported inside $\Lambda_{R/2}$.
For every possible $\ell=L_R$, the domain Markov property,
\eqref{eq:graph-inclusions}, and Lemma~\ref{lem:bc} give
\[
 \phi^1_{\Lambda_R}[A]\le\phi^1_{G_\ell}[A]
 \le\phi^1_{\Lambda_{R/2}}[A],\qquad
 \phi^0_{\Lambda_{R/2}}[A]\le\phi^0_{G_\ell}[A]
 \le\phi^0_{\Lambda_R}[A].
\]
Average the wired and free inequalities separately using
Lemma~\ref{lem:domain}. This proves the middle comparisons and
\eqref{eq:free-sandwich}; the distributions of the two random domains
need not agree. Proposition 1.7 of~\cite{lwz-2025} bounds each box
difference divided by its free probability above and below by
constant multiples of $\Delta$. The RSW bound
\cite[p.~9]{lwz-2025} gives $\phi^0[A]\ge\widetilde c$, uniformly
in these boxes. The condition $1000/\delta\le8\eps R<R/2$ holds,
so the proposition applies at both outer radii.
\end{proof}

\subsection{Parity observables}

For a loop $\ell\prec L_R$ let
\[
 \depth_R(\ell)=\#\{\mu:\ell\preceq\mu\prec L_R,\
                         \mu\text{ surrounds }0\}.
\]
Define $O_R^\pm$ to be $G_R$ intersected with the event that a loop
of odd depth satisfies
$\eps R\mp2<m(\ell)$ and $M(\ell)<(1+\delta)\eps R\pm2$.
Define $E_R^\pm$ with even depth. Every counted loop lies inside
$L_R$ for large $R$. Alternation of types makes it type $D$ exactly
when the depth is odd and $T=P$, or the depth is even and $T=D$.
Lemma~\ref{lem:circuits} therefore gives
\begin{align}\label{eq:parity-bracket}
 \frac{\phi[O_R^-,T=P]}{\phi[G_R,T=P]}
 -\frac{\phi[E_R^+,T=D]}{\phi[G_R,T=D]}
 &\le X_R(\eps)\nonumber\\
 &\le
 \frac{\phi[O_R^+,T=P]}{\phi[G_R,T=P]}
 -\frac{\phi[E_R^-,T=D]}{\phi[G_R,T=D]}.
\end{align}

For the continuum collection $\Gamma$, let $L$ be the maximal loop
surrounding zero with $M(L)<1$, when it exists. Set
\[
 G=\{L\text{ exists},\ m(L)>1/2\},\qquad
 a_\eps=Q_{(1+\delta)\eps}\setminus\cl Q_\eps.
\]
On $G$, an annulus loop is a loop surrounding zero contained in
$a_\eps$; it lies in $D_L$. Its depth is
$\#\{\mu:\gamma\preceq\mu\prec L\}$.
Let $O$ and $E$ be $G$ intersected with the existence of an annulus
loop of odd and even depth, respectively. These events can overlap.
The next section proves their stability, including the existence of
the maximal loop and the preservation of every loop counted in a depth.

\section{Stability of surrounding loops and their parity}\label{sec:stability}

Uniformly close curves need not preserve nesting order when the limiting
curves are nonsimple. We use a stronger property of nested CLE: a deeper
loop has a point strictly inside the component bounded by a shallower
one. This point supplies an order witness for the disjoint lattice
approximations.

\subsection{The chain of loops around a point}

We recall the nested CLE facts used below. In a Jordan domain $D$ containing
zero, write $L_1,L_2,\ldots$ for the successive loops surrounding zero,
and $A_k=D_{L_k}$, $A_0=D$. The loops surrounding zero are exactly
those with nonzero winding
\cite[p.~88]{openai-2026-223f}. The construction and conformal-radius
description in~\cite[pp.~1--3, Proposition 1 and Theorem 1]{ssw-2009}
give
\begin{equation}\label{eq:CLE-chain}
 A_k\subsetneq A_{k-1},\qquad L_k\subset\cl A_{k-1}.
\end{equation}
The strictness follows because the increments
$\log\CR(0,A_{k-1})-\log\CR(0,A_k)$ are independent, identically
distributed, positive random variables with a density. Their partial
sums tend to infinity. At any stopping generation $J$, conditional on
$L_1,\ldots,L_J$, the loops inside $A_J$ form a nested CLE in $A_J$,
with surrounding loops $L_{J+1},L_{J+2},\ldots$.
For nonsmooth complementary components, the CLE construction uses the
continuous boundary extension of the conformal map; these components
have locally connected boundary. The same nesting facts hold there.

Two consequences of~\eqref{eq:CLE-chain} are
\begin{equation}\label{eq:order-witness}
 \gamma\prec\gamma'\quad\Longrightarrow\quad
 \gamma\subset\cl D_{\gamma'},\qquad
 \gamma\cap D_{\gamma'}\ne\varnothing.
\end{equation}
For the second statement, if $L_{k+j}$ avoided $A_{k+j-1}$, then the
connected set $A_{k+j-1}$ containing zero would lie in $A_{k+j}$,
contradicting strictness. Since $A_{k+j-1}\subset A_k$, it gives the
required point. In particular $M(\gamma)\le M(\gamma')$.

The whole-plane law has the same local structure. We use the
large-domain coupling of~\cite[Appendix A, Theorem A.1]{mww-2015}.
For a fixed $r$ and large $n$, couple the whole-plane collection
$\Gamma$ with nested CLE $\Gamma^{(n)}$ in $n\D$. Except on an event
of probability at most $C(r/n)^a$, a conformal map
$\varphi_n:V\to V_n$ identifies the collections restricted inside
the loops surrounding $B(0,r)$. Here $V\supset B(0,r)$ and
$V_n\supset B(0,r)$ are simply connected, $\varphi_n(0)=0$, and
$|\varphi_n'-1|\le C(r/n)^a$ on $B(0,r)$. The normalization at zero
and this domain form of the derivative bound follow from the
construction in~\cite[pp.~35--36]{mww-2015}, as well as its
whole-plane limit. We use no conditioning assertion about the
whole-plane CLE at the specially selected loop $L$.

\begin{lemma}[Almost-sure geometric properties]\label{lem:regular}
Almost surely the whole-plane collection $\Gamma$ has the following
properties.
\begin{enumerate}
\item For every compact set $K$ and $a>0$, only finitely many loops
of Euclidean diameter at least $a$ meet $K$.
\item No loop passes through zero.
\item The loops surrounding zero are totally ordered by $\prec$,
and satisfy~\eqref{eq:order-witness}. Their $M$ values are
nondecreasing along the order. If there is a surrounding loop with
$M<1$, there is a maximal such loop.
\item For each fixed $s>0$, no surrounding loop has $M=s$ or $m=s$.
\end{enumerate}
\end{lemma}

\begin{proof}
Local finiteness is part of the matching state space in
Appendix~\ref{app:topology}. It also follows directly from an
$\eta$-matching to a lattice sample: loops with spherical diameter
greater than $3\eta$ inject into finitely many lattice loops with
spherical diameter greater than $\eta$. On a fixed compact set this
implies the first assertion.

For the second, fix $a>0$ and $0<r<a/100$. Couple rescaled lattice
loops $R_n^{-1}\Gamma(\omega_n)$ to $\Gamma$ as in
Lemma~\ref{lem:skorokhod}. A limiting loop of diameter at least $a$
meeting $\cl B(0,r)$ is matched, for large $n$, to a lattice loop
meeting $B(0,2r)$ and reaching distance at least $a/4$. The adjacent
primal cluster has an open path from $\Lambda_{2rR_n+1}$ to
$\partial\Lambda_{aR_n/6}$. The polynomial one-arm bound
\cite[Proposition 2.2]{duminil-copin-manolescu-2022} and Fatou's lemma
therefore give
\[
 \Pp(\exists\gamma:\diam\gamma\ge a,
                  \gamma\cap\cl B(0,r)\ne\varnothing)
 \le C(12r/a)^b
\]
for some $b>0$. Let $r\downarrow0$, then take $a=1/k$.

To prove the third assertion, fix an integer $r$. In the coupling
with $\Gamma^{(n)}$ just described, every loop inside $B(0,r)$ is in
the coupled restriction. Since $V$ is simply connected, the filled
interior of any such surrounding loop lies in $V$. The map fixing
zero takes $D_\gamma$ onto $D_{\varphi_n\gamma}$ and preserves
inclusion and~\eqref{eq:order-witness}. Thus the desired properties
for these loops follow from the domain chain except with probability
$C(r/n)^a$. Let $n\to\infty$ and then take a countable union over
$r$. The domains $V,V_n$ here are the components containing the
ball after removing surrounding loops. If ``surrounding the ball''
is interpreted as disconnection rather than nonzero winding, these
components may be smaller; they are still simply connected and
contain the ball, which are the only properties used. Finally, above
any given loop with $M<1$, only finitely many surrounding loops can
have $M<1$: they lie in $Q_1$ and have a common positive lower bound
on diameter. This proves existence of the maximum.

For the fourth assertion, the set
$\Sigma=\{M(\gamma),m(\gamma):\gamma\text{ surrounds }0\}$ is
almost surely countable. It is measurably enumerable, for example
by the finite restrictions to compact sets and positive diameter
thresholds, using Appendix~\ref{app:topology}. Scale invariance of
whole-plane CLE implies that $\Pp(s\in\Sigma)$ is constant for
$s>0$. Fubini gives
\[
 \int_1^2\Pp(s\in\Sigma)\,ds
 =\E[\operatorname{Leb}(\Sigma\cap[1,2])]=0.
\]
The constant is therefore zero.
\end{proof}

\subsection{A finite deterministic stability criterion}

Fix $\eps<1/40$ and the width $\delta<1/2$. On the probability-one
event in Lemma~\ref{lem:regular}, with the last assertion applied to
\[
 \calT=\{\eps,(1+\delta)\eps,1/2,1\},
\]
define the finite set and positive margin
\begin{align}\label{eq:margin}
 S^+(\Gamma)&=\{\gamma\text{ surrounding }0:
                        \eps/4<M(\gamma)<3/2\},\nonumber\\
 \tau(\Gamma)&=\min\bigl(\{\eps/20\}\cup
 \{\dist(0,\gamma),|M(\gamma)-t|,|m(\gamma)-t|:
                   \gamma\in S^+(\Gamma),\ t\in\calT\}\bigr)>0.
\end{align}
An $a$-accurate predicate for $M_c(\lambda)<t$ is true when
$M_c(\lambda)<t-a$ and false when $M_c(\lambda)>t+a$; define the
analogous notion for $m_c(\lambda)>t$.

\begin{lemma}[Stability criterion]\label{lem:stability}
Let $\Gamma$ have the preceding properties. Let $\mathcal F$ be a
loop collection around a centre $c$, whose surrounding loops are
totally ordered and have order-monotone $M_c$. Define $G,O,E$ for
$\mathcal F$ using $a$-accurate predicates for their four thresholds,
and suppose the containment predicate at threshold one is inherited
by deeper loops. Suppose there is an injection
$\pi:S^+(\Gamma)\to\mathcal F$ such that:
\begin{enumerate}
\item $d_\infty(\pi\gamma,\gamma)\le e$ for all $\gamma\in S^+$;
\item every surrounding $\lambda\in\mathcal F$ with
$\eps/3<M_c(\lambda)<4/3$ belongs to $\pi(S^+)$;
\item $\gamma\prec\gamma'$ implies $\pi\gamma\prec_c\pi\gamma'$;
\item $|c|+e+a<\tau(\Gamma)/2$.
\end{enumerate}
Then $G,O,E$ for $\mathcal F$ equal those for $\Gamma$, and on $G$
the selected loop of $\mathcal F$ is $\pi L$.
\end{lemma}

\begin{proof}
Every $\gamma\in S^+$ stays more than $2(|c|+e)$ from zero.
A straight-line homotopy of matched parametrizations and the segment
from zero to $c$ therefore preserve winding. Moreover,
\[
 |M_c(\pi\gamma)-M(\gamma)|,
 |m_c(\pi\gamma)-m(\gamma)|\le |c|+e<\tau/2-a.
\]
All four predicates at $\pi\gamma$ agree with their strict limiting
comparisons. Put
\[
 W=\{\lambda:\lambda\text{ surrounds }c,
                  \eps/3<M_c(\lambda)<4/3\}.
\]
The map $\pi$ sends all loops of
$S^+$ with $\eps/2\le M\le5/4$ into $W$, while $W\subset\pi(S^+)$
by assumption. The two total orders and condition 3 make $\pi$ an
order isomorphism onto its image.

Suppose first that $G(\Gamma)$ holds. Then
$1/2<m(L)\le M(L)<1$, so $L\in S^+$, and both predicates hold at
$\pi L$. A larger surrounding loop satisfying the containment
predicate has $M_c>\eps/3$ by monotonicity and $M_c\le1+a<4/3$.
It is thus $\pi\mu$ for some $\mu\succ L$, whose matching predicate
would give $M(\mu)<1$, a contradiction. Hence $\pi L$ is the selected
loop and $G(\mathcal F)$ holds. Conversely, if $G(\mathcal F)$ holds
with selected loop $\lambda_*$, then
$1/2-a\le M_c(\lambda_*)\le1+a$, so $\lambda_*\in W$ and
$\lambda_*=\pi\gamma_*$. The predicates give
$m(\gamma_*)>1/2$ and $M(\gamma_*)<1$. The maximal loop $L$ of
$\Gamma$ therefore exists. If $L\succ\gamma_*$, its image is a
larger loop satisfying containment, again a contradiction. Thus
$L=\gamma_*$ and the selected loops agree.

On $G$, every limiting annulus loop belongs to $S^+$. The predicate
comparison sends it to an annulus loop of $\mathcal F$. Conversely,
every annulus loop of $\mathcal F$ has
$\eps-a<M_c<(1+\delta)\eps+a$, hence belongs to $W$ and comes from
a limiting annulus loop. For any such $\gamma$, every surrounding
loop between $\pi\gamma$ and $\pi L$ has $M_c$ in
$(\eps/3,4/3)$ by monotonicity. It therefore corresponds to exactly
one loop between $\gamma$ and $L$. Depths, and consequently both
parity events, agree.
\end{proof}

\begin{lemma}[The two applications]\label{lem:applications}
The criterion applies in each of the following situations.
\begin{enumerate}
\item A homeomorphism $\varphi:V\to V'$ between simply connected
domains, with $V\supset B(0,3)$, $\varphi(0)=0$ and
$|\varphi(w)-w|\le\theta$ on $B(0,3)$, bijectively maps loops of
$\Gamma$ in $V$ onto those of another collection $\Gamma'$ in $V'$.
If $\Gamma'$ has the chain properties of Lemma~\ref{lem:regular},
then $G,O,E$ agree whenever $2\theta<\tau(\Gamma)$.
\item Under the almost-sure matching coupling, the rescaled lattice
collection $R_n^{-1}\Gamma(\omega_n)$ satisfies the criterion for
all large $n$, with centre either zero or $(1/2,1/2)/R_n$ and with
the discrete predicates defining $G_R,O_R^\pm,E_R^\pm$.
\end{enumerate}
\end{lemma}

\begin{proof}
In the first case take $\pi=\varphi$, $c=a=0$, $e=\theta$.
Every loop of $S^+$ lies in $Q_{3/2}\subset B(0,2.2)$. Simple
connectivity makes $\varphi(D_\gamma)=D_{\varphi\gamma}$, so order
is preserved. To check surjectivity in the relevant size window,
note that $2\theta<\tau\le\eps/20$ implies both
$\theta<\eps/12$ and $\theta<0.3$. The image of $B(0,3)$ contains
$B(0,1.9)$ because its boundary is at distance at least $2.7$ from
zero. A surrounding loop of $\Gamma'$ with
$\eps/3<M<4/3$ lies in $\cl Q_{4/3}\subset B(0,1.9)$ and is
$\varphi\gamma$ for a loop $\gamma\subset B(0,3)$. The displacement
bound gives $\eps/4<M(\gamma)<3/2$, so $\gamma\in S^+$.

For the lattice case, order, monotonicity and inherited containment
hold for the disjoint Jordan loops. The finite set $S^+$ is matched
injectively for large $n$, with Euclidean errors $e_n\to0$.
Any lattice loop in the required window lies in $Q_2$ and has
diameter greater than $\eps/3$. Its matching partner lies in the
finite collection
\[
 F=\{\gamma\in\Gamma:\diam\gamma\ge\eps/4,
                      \gamma\cap\cl Q_2\ne\varnothing\}.
\]
No member of $F$ meets zero. Once the matching error and centre shift
are smaller than $\min_{\gamma\in F}\dist(0,\gamma)$, winding is
preserved. The partner then surrounds zero and has
$\eps/4<M<3/2$, proving condition 2.

For order preservation take $\gamma\prec\gamma'$ in $S^+$.
By~\eqref{eq:order-witness} choose $x\in\gamma\cap D_{\gamma'}$
and a compact path from $x$ to zero in $D_{\gamma'}$, at positive
distance $\rho$ from $\gamma'$. If $x_n\in\pi_n\gamma$ is close
to $x$, the path augmented by the segments $[x_n,x]$ and $[0,c_n]$
avoids $\pi_n\gamma'$ for large $n$. Thus $\pi_n\gamma$ meets the
interior of $\pi_n\gamma'$. The lattice loops are disjoint Jordan
curves, so the former is wholly inside the latter. Finitely many
pairs give condition 3 simultaneously. Finally, the lattice
containment and all shifted thresholds are $a_n$-accurate with
$a_n=3/R_n$. This includes the tile-redrawing error and both centre
choices. Condition 4 follows for large $n$.
\end{proof}

\subsection{Self-duality balances the enclosing type}

\begin{lemma}[Type symmetry for the parity events]\label{lem:type}
For $H_R\in\{G_R,O_R^-,O_R^+,E_R^-,E_R^+\}$, let
$H\in\{G,O,O,E,E\}$ be its continuum counterpart. Then
\begin{equation}\label{eq:type-limits}
 \phi[H_R,T=P]\longrightarrow\tfrac12\Pp(H),\qquad
 \phi[H_R,T=D]\longrightarrow\tfrac12\Pp(H).
\end{equation}
\end{lemma}

\begin{proof}
First, the coupling and Lemma~\ref{lem:applications}(2) give
$\one_{H_{R_n}}\to\one_H$ almost surely along every sequence
$R_n\to\infty$. Thus $\phi(H_R)\to\Pp(H)$ by bounded convergence.

Let $v=-(1/2,1/2)$ and let $\sigma\omega=v+\omega^*$ be translated
duality. Critical self-duality and uniqueness imply
$\phi\circ\sigma^{-1}=\phi$. It translates the same unoriented
interfaces and exchanges their types. Use primes for the events and
selected loop defined in the dual boxes centred at $(1/2,1/2)$.
Then
\[
 \phi[H_R,T=P]=\phi[H_R',T'=D].
\]
The redrawing tolerance is less than $1/50$ in lattice units and
does not change any combinatorial relation. Therefore
\[
 |\phi[H_R,T=P]-\phi[H_R,T=D]|
 \le\phi(H_R\mathbin\triangle H_R')
       +\phi(G_R\cap\{L_R\ne L_R'\}).
\]
Both right-hand events depend only on the unoriented collection.
Lemma~\ref{lem:applications}(2) applies simultaneously to the two
centres: eventually both event indicators equal $\one_H$, and on
$G$ both selected loops are the match of the same limiting $L$.
Outside $G$, both $G_R$ indicators eventually vanish. Bounded
convergence sends the displayed bound to zero. Combining this with
the limit of $\phi(H_R)$ proves~\eqref{eq:type-limits}.
\end{proof}

\section{The continuum parity difference}\label{sec:parity}

We now compute the right-hand side of~\eqref{eq:roadmap-limit}.
The continuum estimate is first applied in a bounded domain, where
the nested CLE Markov property at a stopping generation is available.
The stability criterion then passes it to the plane.

Fix once and for all
$0<\delta<\min(1/2,\delta_0(\kappa))$, where $\delta_0$ is the
constant in~\cite[Definition 3.2]{lwz-2025}. For a Jordan curve
$\eta\subset\D$ around zero, their radius $r(\eta)$ is the inner
radius of the round annulus conformally equivalent to the component
between $\eta$ and $\partial\D$. In particular, if
$\eta\subset\{a\le|z|\le b\}$, monotonicity of annular modulus gives
$a\le r(\eta)\le b$.
An annulus $\calA\subset\D$ is an $u$-scale annular domain if its
inner and outer boundaries have these radii in $(u/2,2u)$, and the
ratio of the conformal radii of their interiors is at least
$(1+\delta_0)^{-1}$. Proposition 3.3 of~\cite{lwz-2025} states that
for $\kappa<6$, uniformly over these annuli as $u\downarrow0$,
\begin{equation}\label{eq:LWZ-continuum}
 \Pp_\D(A^{\rm odd}(\calA))-\Pp_\D(A^{\rm even}(\calA))
 \asymp u^{\iota_\kappa}\Pp_\D(A^{\rm even}(\calA)).
\end{equation}
Here the events ask for a loop surrounding zero, contained in
$\calA$, whose nesting level counted from $\partial\D$ is odd or
even. The estimate is a statement about nested CLE in the disk.

\begin{proposition}[Plane parity estimate]\label{prop:parity}
There are $\eps_0>0$ and $0<c_3<C_3<\infty$, depending only on the
fixed parameters, such that for $0<\eps<\eps_0$,
\begin{equation}\label{eq:plane-parity}
 c_3\eps^{\iota_\kappa}\Pp(E)
 \le\Pp(O)-\Pp(E)
 \le C_3\eps^{\iota_\kappa}\Pp(E).
\end{equation}
\end{proposition}

\begin{proof}
Consider nested CLE in $n\D$, $n\ge4$, with surrounding loops
$L_1,L_2,\ldots$. Let $J=\min\{k:M(L_k)<1\}$, allowing $J=\infty$.
Containment is inherited by deeper loops, so $L_J$ is exactly the
selected loop $L^{(n)}$ when it exists. This is a stopping generation,
since $\{J=k\}$ is determined by $L_1,\ldots,L_k$.

On $G^{(n)}=\{J<\infty,m(L_J)>1/2\}$ put $U=D_{L_J}$ and choose
$\psi:\D\to U$ with $\psi(0)=0$, $\psi'(0)=\rho>0$. The inclusions
$B(0,1/2)\subset U\subset Q_1\subset B(0,\sqrt2)$ imply
\begin{equation}\label{eq:rho-bounds}
 1/2\le\rho=\CR(0,U)\le\sqrt2.
\end{equation}
The annulus $a_\eps$ lies compactly inside $U$. Its loops have depth
$k$ precisely when they are $L_{J+k}$. Conditional on the loops
through generation $J$, the map $\psi^{-1}$ therefore identifies
the conditional probabilities of $O^{(n)}$ and $E^{(n)}$ with
$A^{\rm odd}(\calA)$ and $A^{\rm even}(\calA)$ for
$\calA=\psi^{-1}(a_\eps)$.

We verify uniformly that $\calA$ is an annulus of the scale required
by~\eqref{eq:LWZ-continuum}. The normalized inverse
$h(w)=2\rho\psi^{-1}(w/2)$ is univalent in $\D$, fixes zero, and
has derivative one there. Koebe's growth theorem gives, for $|z|<1/2$,
\begin{equation}\label{eq:koebe}
 \frac{|z|}{\rho(1+2|z|)^2}
 \le|\psi^{-1}(z)|
 \le\frac{|z|}{\rho(1-2|z|)^2}.
\end{equation}
For $s\in\{\eps,(1+\delta)\eps\}$ and $\eps\le0.015$, the curve
$\psi^{-1}(\partial Q_s)$ lies in the round annulus with radii
$s/[\rho(1+6\eps)^2]$ and $\sqrt2s/[\rho(1-6\eps)^2]$.
Thus the radii $r$ of both boundaries of $\calA$ lie in
\[
 [\eps/(1.1881\rho),\ 1.5\sqrt2\eps/(0.8281\rho)]
 \subset[0.841\eps/\rho,2.562\eps/\rho]
 \subset(u/2,2u),\qquad u=1.3\eps/\rho.
\]
The conformal-radius ratio is exactly
\[
 \frac{\CR(0,\psi^{-1}(Q_\eps))}
      {\CR(0,\psi^{-1}(Q_{(1+\delta)\eps}))}
 =\frac1{1+\delta}\ge\frac1{1+\delta_0}.
\]
Indeed $\CR(0,\psi^{-1}(Q_s))=s\CR(0,Q_1)/\rho$.
This verifies every condition for an $u$-scale annular domain.

Let $c_L,C_L$ be the constants and $u_0$ a sufficiently small
threshold in~\eqref{eq:LWZ-continuum}. By~\eqref{eq:rho-bounds},
$u/\eps\in[1.3/\sqrt2,2.6]$. Since $1/2<\iota_\kappa<5/4$,
\[
 0.9\eps^{\iota_\kappa}\le u^{\iota_\kappa}
 \le3.4\eps^{\iota_\kappa}.
\]
Here $(1.3/\sqrt2)^{5/4}>0.90008$ and $2.6^{5/4}<3.302$,
so both comparisons have strict slack. For
$\eps<\min(0.015,u_0/2.6)$, apply~\eqref{eq:LWZ-continuum}
conditionally and integrate over $G^{(n)}$. This proves
\eqref{eq:plane-parity} for $\Gamma^{(n)}$, with
$c_3=0.9c_L$, $C_3=3.4C_L$, independently of $n$.

Finally couple $\Gamma^{(n)}$ and $\Gamma$ using the large-domain
coupling with radius three. Except on a set of probability
$C(3/n)^a$, its conformal map fixes zero and satisfies
$|\varphi_n'-1|\le\theta_n=C(3/n)^a$ on $B(0,3)$.
Integration along radial segments gives
$|\varphi_n(w)-w|\le3\theta_n$ there. By
Lemma~\ref{lem:applications}(1), each $H\in\{G,O,E\}$ has equal
indicators in the two collections if $\tau(\Gamma)>6\theta_n$.
Consequently
\[
 |\Pp(H(\Gamma^{(n)}))-\Pp(H(\Gamma))|
 \le C(3/n)^a+\Pp(\tau\le6\theta_n)\longrightarrow0.
\]
The last term vanishes because $\tau>0$ almost surely. Passing to
the limit proves the proposition.
\end{proof}

\begin{lemma}[A positive enclosing event]\label{lem:positive}
$\Pp(G)>0$.
\end{lemma}

\begin{proof}
For large $R$, require a dual open circuit in
$\Lambda_{0.95R}\setminus\Lambda_{0.9R}$ and a primal open circuit
in $\Lambda_{0.8R}\setminus\Lambda_{0.7R}$. We give the uniform
RSW construction because these annuli have fixed small widths.

For an annulus with radii $a<b$, use its four strips
$[-b,b]\times[a,b]$, $[-b,b]\times[-b,-a]$ and their quarter-turn
rotations. Long crossings in all four strips join in their corner
squares to give a circuit. Their aspect ratio is $2b/(b-a)$, equal
to $38$ for the outer annulus and $16$ for the inner one.
The rectangle RSW theorem
\cite[Theorem 2.1]{duminil-copin-manolescu-2022} applies uniformly
over boundary conditions on any graph containing the rectangles
with fixed proportional margins. Dual long crossings follow by
complementing primal short crossings and using the upper RSW bound;
lattice rounding changes the strips by at most one spacing.

Apply these bounds to the four outer dual strips inside $\Lambda_{2R}$.
They are decreasing events, so FKG gives the dual circuit probability
at least $c^4$. Reveal the outermost such dual circuit
$\widehat C=\lambda$. Its exterior determination and the closed
primal edges crossing it leave free FK measure in $D(\lambda)$.
This graph contains $\Lambda_{0.85R}$, so it contains the four inner
strips with margins $0.05R$. RSW and FKG for their primal crossings
give the inner circuit with conditional probability at least $c^4$.
Thus the two circuits coexist with probability at least $c^8$.

The outer boundary $\ell$ of the primal cluster of the inner circuit
lies inside the dual circuit. It is contained in $\Lambda_R$ and
satisfies $m(\ell)\ge0.7R-1$. Therefore $L_R\succeq\ell$ exists
and $m(L_R)\ge m(\ell)>R/2+2$ for large $R$. The two circuits force
$G_R$. Since Lemma~\ref{lem:type} also gives
$\phi(G_R)\to\Pp(G)$, the latter is at least $c^8$.
\end{proof}

\begin{proposition}[Limit of the random-domain comparison]\label{prop:limit}
For every sufficiently small fixed $\eps>0$,
\begin{equation}\label{eq:X-limit}
 X(\eps):=\lim_{R\to\infty}X_R(\eps)
 =\frac{\Pp(O)-\Pp(E)}{\Pp(G)},\qquad
 c_3\widetilde c\eps^{\iota_\kappa}
 \le X(\eps)\le C_3\eps^{\iota_\kappa}.
\end{equation}
\end{proposition}

\begin{proof}
Lemmas~\ref{lem:type} and~\ref{lem:positive} show that each
conditioning event has positive probability for large $R$.
Both bounds in~\eqref{eq:parity-bracket} tend to the displayed ratio.
This proves existence and the formula for $X$.
The free comparison~\eqref{eq:free-sandwich} and the annulus RSW
bound give $\phi[A\mid T=D,G_R]\ge\widetilde c$.
Also $A\cap\{T=D\}\cap G_R\subset E_R^+\cap\{T=D\}$.
Passing to the limits in Lemma~\ref{lem:type} gives
\[
 \widetilde c\le\frac{\Pp(E)}{\Pp(G)}\le1.
\]
Proposition~\ref{prop:parity} now proves both inequalities in
\eqref{eq:X-limit}.
\end{proof}

\section{Uniform mixing and the scaling relations}\label{sec:exponents}

\subsection{From fixed ratios to the exponent}

\begin{proof}[Proof of Theorem~\ref{thm:mixing}]
Propositions~\ref{prop:sandwich} and~\ref{prop:limit} imply
\[
 \limsup_R\Delta(\eps R,R)
 \le(c\widetilde c)^{-1}C_3\eps^{\iota_\kappa},\qquad
 \liminf_R\Delta(\eps R,R/2)
 \ge C^{-1}c_3\widetilde c\eps^{\iota_\kappa}.
\]
In the second inequality set $R'=R/2$ and then rename $2\eps$ as
$\eps$. This proves~\eqref{eq:fixed-ratio}, with constants
independent of the small ratio.

The quasi-multiplicativity theorem
\cite[Theorem 1.6(ii)]{duminil-copin-manolescu-2022} gives
\begin{equation}\label{eq:qm}
 \Delta(r)\Delta(r,R)\asymp\Delta(R),\qquad 1\le r\le R.
\end{equation}
We also use their Proposition 1.8: for some $\delta_8>0$,
\begin{equation}\label{eq:interpolation}
 \delta_8(r/R)^{2-\delta_8}\le\Delta(r,R)\le1.
\end{equation}
Consequently, for each small fixed $\eps$, there is
$R_0=R_0(\eps)$ such that
\begin{equation}\label{eq:one-step}
 c'\eps^{\iota_\kappa}\le
 \frac{\Delta(R)}{\Delta(\eps R)}
 \le C'\eps^{\iota_\kappa},\qquad R\ge R_0,
\end{equation}
where $c',C'$ do not depend on $\eps$. Enlarge $R_0$ if necessary
to ensure that all radii used below are at least one.

Iterate~\eqref{eq:one-step} at $R=\eps^{-n}R_0$.
If an arbitrary $R$ lies between two consecutive such scales,
\eqref{eq:qm} and~\eqref{eq:interpolation} compare its $\Delta$
value with either endpoint by factors bounded in terms of $\eps$
only: for a ratio at most $\eps^{-1}$ the lower bound in
\eqref{eq:interpolation} is at least $\delta_8\eps^2$.
Writing $K=\max(|\log c'|,|\log C'|)$, the logarithmic error obeys
\[
 \limsup_{R\to\infty}
 \left|\frac{\log\Delta(R)}{\log R}+\iota_\kappa\right|
 \le\frac K{\log(1/\eps)}.
\]
Letting $\eps\downarrow0$ proves the one-scale exponent.

Uniformity in the inner radius needs the same iteration before
taking that limit. For every $r\ge R_0$, start at $r$ and iterate
through $\eps^{-n}r$. All intermediate scales satisfy
\eqref{eq:one-step}. The final bounded-ratio interpolation and
\eqref{eq:qm} have constants independent of $r$. Hence, uniformly
for $r\ge R_0$ as $R/r\to\infty$,
\[
 \left|\frac{\log\Delta(r,R)}{\log(r/R)}-\iota_\kappa\right|
 \le\frac K{\log(1/\eps)}+o(1).
\]
For $1\le r<R_0$, quasi-multiplicativity instead gives
\[
 \Delta(r,R)\asymp\Delta(R_0,R)\Delta(r,R_0),\qquad
 \delta_8R_0^{-2}\le\Delta(r,R_0)\le1.
\]
The extra logarithmic error is
$O(\log R_0)/\log(R/r)$, uniformly over these radii, and
$\log(R/r)=\log(R/R_0)+O(\log R_0)$. The same limiting bound
therefore holds for all $r\ge1$. Now let $\eps\downarrow0$.
\end{proof}

\subsection{Correlation length and specific heat}

\begin{proof}[Proof of Corollary~\ref{cor:thermal}]
The near-critical scaling relations
\cite[Theorem 1.11, (1.27)--(1.28)]{duminil-copin-manolescu-2022},
with the equivalence of correlation and characteristic lengths from
their Theorem 1.3, state
\begin{equation}\label{eq:thermal-scaling}
 \Delta(\xi(p))\asymp\xi(p)^{-2}|p-\pc|^{-1},\qquad
 f''(p)\asymp\sum_{\ell\le\xi(p)}\ell\Delta(\ell)^2.
\end{equation}
The mixing rates on the right are critical. Since $\xi(p)\to\infty$
and $\iota_\kappa<2$, the first relation gives
\[
 \xi(p)^{2-\iota_\kappa+o(1)}=|p-\pc|^{-1},
\]
and therefore~\eqref{eq:nu}. If $q>2$, then $\iota_\kappa<1$,
so the second relation gives
\[
 \sum_{\ell\le\xi}\ell^{1-2\iota_\kappa+o(1)}
 =\xi^{2-2\iota_\kappa+o(1)}.
\]
Thus $\alpha=(2-2\iota_\kappa)\nu=2-2\nu$.
For $q<2$, $\iota_\kappa>1$, and the infinite series converges,
which proves boundedness. At $q=2$, the logarithmic specific-heat
divergence is classical and is not inferred from this power-counting
step.

For completeness, the cited Theorem 1.11 prints the first and last
relations for $p>\pc$. Its proof of (1.27), Section 8.2.3, covers
$p<\pc$ by the same argument. The proof of (1.28) in Section 8.2.4
has no sign restriction: it uses Lemma 5.3 and Theorem 1.6(iii), both
valid on the two sides for scales below the characteristic length.
These proof statements give the two-sided assertions used here.
\end{proof}

\subsection{Consequences using the one-arm exponent}

\begin{proof}
The near-critical relations
\cite[(1.25)--(1.26)]{duminil-copin-manolescu-2022} are
\[
 \theta(p)\asymp\pi_1(\xi(p))\quad(p>\pc),\qquad
 \chi(p)\asymp\xi(p)^2\pi_1(\xi(p))^2\quad(p\ne\pc).
\]
Combining~\eqref{eq:nu} and~\eqref{eq:one-arm} proves the first two
claims. The susceptibility relation is stated on both sides; its
use of the correlation-length exponent below $\pc$ is justified in
the preceding proof.

The critical relations
\cite[Theorems 1.9--1.10]{duminil-copin-manolescu-2022} give
\[
 \phi[0\leftrightarrow z]\asymp\pi_1(|z|)^2,\qquad
 \theta(\pc,h)\asymp\pi_1(s(1/h)),\qquad
 s(n)=\min\{r\in\N:r^2\pi_1(r)\ge n\}.
\]
Since $x_1<2$,~\eqref{eq:one-arm} implies
$s(n)=n^{1/(2-x_1)+o(1)}$. Substitution yields
$\eta=2x_1$ and $1/\delta_{\rm mag}=x_1/(2-x_1)$.
These last two deductions do not use the mixing-rate theorem.
At $q=3$, $x_1=2/15$ and $\nu=5/6$, giving the stated values.
\end{proof}

The plane argument uses a specific observable whose probability is
monotone in boundary conditions. It therefore does not assert
convergence in a fixed domain, or an unrestricted conditional
convergence theorem at every random loop. At $q=1$, free and wired
laws coincide, so $\Delta$ vanishes identically and the mixing-rate
statement has no analogue in the form used here.

\section{Lower bounds for alternating arms}\label{sec:arms}

This section gives a companion application of interface convergence.
It uses the chordal limit rather than the whole-plane loop limit.
We use the arm notation and rounding convention of
Theorem~\ref{thm:arms}. All constants may depend on the fixed $q,j$.

The two-arm value $\alpha_2=1-\kappa/8$ is already known in this
generality from~\cite[Lemma 5.5]{openai-2026-223b}, which gives both
bounds. Theorem~\ref{thm:arms} uses only the lower estimate for the
interior SLE arm event in~\cite[Proposition 3(20)]{wu-2018}.
It supplies no exact exponent for $j\ge2$.

\subsection{Crossings of a curve and arms of its configuration}

For a continuous curve $\gamma$ and $0<s<S$, let
$K_m^{\rm op}(\gamma;z;s,S)$ mean that there are $m$ parameter
intervals with disjoint interiors, each containing a point at
distance strictly less than $s$ from $z$ and a point at distance
strictly greater than $S$. Define $K_m^{\rm cl}$ using weak
inequalities. The first event is open in uniform curve distance
modulo increasing reparametrization: its finitely many strict
witness inequalities have a positive common margin. The second
is closed: under uniform convergence, pass to a subsequence of the
ordered interval endpoints and witness times. No interval can
collapse, since it has displacement at least $S-s$ and the limiting
curve is uniformly continuous. These observations also show
\begin{equation}\label{eq:crossing-events}
 K_m^{\rm op}(s,S)\subset K_m^{\rm cl}(s,S)
 \subset K_m^{\rm op}(2s,S/2).
\end{equation}

Use Dobrushin approximations $D_N$ of the unit disk with mesh $1/N$
and marked points $-1,1$, free on the counterclockwise arc and
wired on the other arc. Let $\eta_N$ be the distinguished medial
interface. The chordal convergence theorem
\cite[Theorem 1.1(i)]{openai-2026-223f} gives
$\eta_N\Rightarrow\eta_\D$, chordal $\mathrm{SLE}_\kappa$ from
$-1$ to $1$, along every mesh sequence.

\begin{lemma}[Crossings give actual arms]\label{lem:crossing-arms}
Suppose $S\ge8s>0$, $B(z,2S)\subset\D$, and $z$ is a lattice
centre. For mesh sufficiently small compared with $s$,
$K_{2j}^{\rm cl}(\eta_N;z;s,S)$ implies $2j$ alternating actual
arms in the circular annulus with radii $2s,S/2$. It therefore
implies the square-annulus event with inner radius $2s$ and outer
radius $S/(2\sqrt2)$, in physical units.
\end{lemma}

\begin{proof}
This is the local territorial counting argument of
\cite[Lemma 12.3]{openai-2026-223f}. We include its geometric content
to specify the role of actual paths. Extract from each time interval
a radial subleg between intermediate radii strictly inside the
original rims. Resolve each medial switch into its two disjoint
rounded arcs. Distinct chronological passages use distinct arcs,
even if the straight drawing visited the same medial vertex.
The extracted passages are thus disjoint crosscuts, with a cyclic
order in the annulus.

Each crosscut has opposite-colour banks. The local switch rule makes
each bank shadow an actual open path of its colour within one tile:
the appropriate same-colour corners are connected precisely by the
available open diagonal. No boundary identification is counted as
a path. List the banks cyclically and compress consecutive
same-colour runs. Each separator contributes a colour transition,
so at least $2j$ alternating entries remain. Retain $2j$ of them.
Opposite-colour shadows cannot cross because a primal edge and its
dual cannot both be open. Retained same-colour banks have
opposite-colour radial banks between them in both cyclic directions;
these separate their strips, so their shadows cannot meet in the
cropped annulus. Keep the tails through the wider rims before
restricting to last exits and first entries, and erase loops in
the walks. This gives the disjoint actual arms with their boundary
order. Finally restrict from the circular annulus to the square
annulus. The radius condition ensures its rims are correctly ordered.
\end{proof}

\begin{lemma}[Changing distant boundary conditions]\label{lem:arm-mixing}
There are $K,C<\infty$ such that, for any finite graph
$G\supset\Lambda_{KS}(z)$ and any boundary condition $\xi$,
\[
 C^{-1}\pi_{2j}(s,S)
 \le\phi^\xi_G[A_{2j}(z;s,S)]
 \le C\pi_{2j}(s,S).
\]
The same comparison holds for the disk approximations in their
buffered interior.
\end{lemma}

\begin{proof}
Proposition 2.9(2.6) of~\cite{duminil-copin-manolescu-2022}
applies to every event supported in the smaller box, including
mixed-colour arm events. For two boundary conditions on
$\Lambda_{KS}(z)$ it gives
\[
 |\phi^\zeta[A]-\phi^{\zeta'}[A]|
 \le K^{-c_{\rm mix}}\phi^\zeta[A].
\]
Choose $K$ large enough that $K^{-c_{\rm mix}}\le1/2$, enlarging
it to absorb one-edge support layers. The two laws being compared
induce mixtures of such boundary conditions by the domain Markov
property. Averaging the constant comparison proves the claim.
\end{proof}

We will also use quasi-multiplicativity
\cite[Proposition 6.3]{dmt-2021}:
\begin{equation}\label{eq:arms-qm}
 c_7\pi_{2j}(r,R)\le
 \pi_{2j}(r,\rho)\pi_{2j}(\rho,R)
 \le C_7\pi_{2j}(r,R),\qquad r\le\rho\le R.
\end{equation}
For every fixed $a>1$,
\begin{equation}\label{eq:arms-fixed}
 \inf_{r\ge r_j}\pi_{2j}(r,ar)>0.
\end{equation}
Here is a direct construction of the last bound. Place $2j$
disjoint alternating-colour polygonal corridors across the annulus,
with widths proportional to $r$. Each corridor consists of finitely
many overlapping rectangles of bounded aspect ratio. RSW, uniformly
over induced boundary conditions, and FKG for its single colour
give a connected crossing of that corridor with positive probability.
For dual corridors use critical duality. Impose the different
corridors successively using their conditional RSW bounds; no FKG
comparison between opposite-colour events is needed. The finite
product is independent of $r$. Finitely many smaller admissible
radii are absorbed by nonemptiness and finite energy.

\subsection{An open continuum lower event}

Let $\eta$ be chordal $\mathrm{SLE}_\kappa$ in $\mathbb H$ from
zero to infinity. Fix $R_0\ge4$ from~\cite[Lemma 10]{wu-2018} and
$y_0=-2R_0$. The lower half of its Proposition 3(20) gives
\begin{equation}\label{eq:wu-lower}
 \Pp\bigl(E^\alpha_{2j}(\eps,i,y_0)\cap F\bigr)
 \ge c\eps^{\alpha_{2j}},\qquad
 F=\{\eta[0,\tau_1]\subset B(0,R_0)\}.
\end{equation}
We recall just the defining properties needed for the transfer.
On this event the successive stopping times obey
\[
 0<\tau_1<\sigma_1<\tau_2<\cdots<\sigma_{j-1}<\tau_j<T_i.
\]
Each $\eta(\tau_k)$ is on $\partial B(i,\eps)$, and each
$\eta(\sigma_k)$ is on the negative real ray to the left of $y_0$;
$T_i$ is the swallowing time of $i$. Wu's event imposes further
conditions on the available arc of the small circle, which only
restrict this event. In applying~\eqref{eq:wu-lower}, choose its
fixed auxiliary angular parameter smaller than
$\min(1/16,1/(2R_0))$, independently of the mesh and $\eps$.

The initial point is distance one from $i$. Transience of SLE
provides a time $t_* >\tau_j$ with $|\eta(t_*)-i|>1/2$.
The $2j$ intervals
\[
 [0,\tau_1],\ [\tau_1,\sigma_1],\
 [\sigma_1,\tau_2],\ldots,
 [\sigma_{j-1},\tau_j],\ [\tau_j,t_*]
\]
have disjoint interiors, and each crosses strictly between radii
$2\eps$ and $1/2$ about $i$. Thus
\begin{equation}\label{eq:wu-inclusion}
 E^\alpha_{2j}(\eps,i,y_0)\cap F
 \subset K_{2j}^{\rm op}(\eta;i;2\eps,1/2).
\end{equation}
Only~\eqref{eq:wu-lower}, not an upper estimate for the event on
its left, enters the argument.

\begin{proposition}[Fixed-ratio arm lower estimate]\label{prop:arm-ratio}
For all sufficiently small fixed $\eps>0$,
\[
 \liminf_{N\to\infty}\pi_{2j}(\eps N,N)
 \ge c\eps^{\alpha_{2j}}.
\]
\end{proposition}

\begin{proof}
Use the reflected Möbius map
$\psi(w)=\varphi_0(-\cl w)$, where
$\varphi_0(w)=(w-i)/(w+i)$. Reflection preserves the SLE law,
and $\psi$ takes $i$ to zero, a lattice centre at every mesh.
It takes the negative and positive real rays to the free and wired
arcs of the disk in the stated convention. There are fixed
$C_1\ge1$ and $\rho_1>0$ such that
\[
 \psi(B(i,2\eps))\subset B(0,C_1\eps),\qquad
 |\psi(w)|>\rho_1\quad\text{if }|w-i|>1/2.
\]
Shrink $\rho_1$ so that $\rho_1\le1/(8K)$ for
Lemma~\ref{lem:arm-mixing}, and then choose $\eps_0$ with
$8C_1\eps_0\le\rho_1$. The transported event in
\eqref{eq:wu-inclusion} is contained in
$K_{2j}^{\rm op}(\eta_\D;0;C_1\eps,\rho_1)$.

For fixed $\eps$, openness and chordal convergence give
\[
 \liminf_N\Pp\bigl(K_{2j}^{\rm op}
                    (\eta_N;0;C_1\eps,\rho_1)\bigr)
 \ge\Pp(E^\alpha_{2j}(\eps,i,y_0)\cap F).
\]
Lemma~\ref{lem:crossing-arms} turns each discrete crossing event
into arms with radii $2C_1\eps N$ and $\rho' N$, where
$\rho'=\rho_1/(2\sqrt2)$. The disk approximations contain the
required larger box with strict margin. By
Lemma~\ref{lem:arm-mixing},
\[
 \pi_{2j}(2C_1\eps N,\rho'N)
 \ge C^{-1}\Pp\bigl(K_{2j}^{\rm op}
                    (\eta_N;0;C_1\eps,\rho_1)\bigr).
\]
Finally~\eqref{eq:arms-qm} in its product-to-whole direction and
\eqref{eq:arms-fixed} compare the last arm probability from above
by $C'\pi_{2j}(\eps N,N)$. The two added annuli have the fixed
ratios $2C_1$ and $1/\rho'$. The constants are independent of
$\eps,N$. Apply~\eqref{eq:wu-lower}. Since convergence holds along
every mesh sequence, this proves the full liminf. The mesh limit
has been taken at fixed $\eps$ throughout.
\end{proof}

\begin{proof}[Proof of Theorem~\ref{thm:arms}]
Take an integer $M>1$ and enlarge $C_7$ to at least one.
Proposition~\ref{prop:arm-ratio} allows a positive
$\eta(M)\downarrow0$ with
$\liminf_n\pi_{2j}(n,Mn)\ge M^{-\alpha_{2j}-\eta(M)}$.
The positive slack gives $n_0(M)$ such that
\[
 \pi_{2j}(n,Mn)\ge M^{-\alpha_{2j}-2\eta(M)}
 \quad\text{for all }n\ge n_0(M).
\]
Put $b_M=\alpha_{2j}+2\eta(M)+\log C_7/\log M$.
For $r\ge n_0$ and $L=\lceil\log(R/r)/\log M\rceil$,
restriction of arms and~\eqref{eq:arms-qm} give
\[
 \pi_{2j}(r,R)\ge\pi_{2j}(r,M^Lr)
 \ge M^{-Lb_M}\ge M^{-b_M}(R/r)^{-b_M}.
\]
For $r_j\le r<n_0$, glue first at $n_0$.
The finitely many probabilities $\pi_{2j}(r,n_0)$ have a positive
minimum. The same estimate follows with a new positive prefactor
$A_M$ independent of $r,R$. Hence uniformly over admissible inner
radii,
\[
 \frac{\log\pi_{2j}(r,R)}{\log(R/r)}
 \ge-b_M+\frac{\log A_M}{\log(R/r)}.
\]
Let $R/r\to\infty$ first, and then $M\to\infty$.
\end{proof}

\appendix
\section{Matching topology and probability limits}\label{app:topology}

This appendix supplies a metric realization of the matching topology
and the measurable loop observables used in the proof. The metric
construction is given explicitly; in particular, it does not require
the least matching error itself to satisfy the triangle inequality.

\subsection{A separable metric on loop collections}

Equip the Riemann sphere with chordal distance
\[
 \chi(z,w)=\frac{2|z-w|}{\sqrt{(1+|z|^2)(1+|w|^2)}},\qquad
 \chi(z,\infty)=\frac2{\sqrt{1+|z|^2}}.
\]
Let $d_{\calL}$ be the infimum of the uniform chordal distance
between parametrizations of two loops, allowing reparametrization
and reversal, and identify loops at distance zero. This is a metric
on the resulting loop space $\calL$. The space is separable, because
continuous maps of the circle to the sphere are uniformly
approximated by piecewise great-circle curves through a countable
dense set. Moreover
\begin{equation}\label{eq:diam-lipschitz}
 |\diam_\chi\gamma-\diam_\chi\gamma'|
 \le2d_{\calL}(\gamma,\gamma').
\end{equation}
The spherical and Euclidean uniform distances are locally comparable
near every bounded loop.

Let $S$ be the space of multisets of nondegenerate loops such that,
for every $a>0$, only finitely many members have chordal diameter
greater than $a$. Multiplicities are retained. An $a$-matching is a
partial bijection between two collections, with paired-loop distance
at most $a$, covering every loop of diameter greater than $a$ in
both collections. Let $d(F,F')$ be the infimum of all such $a$.

\begin{lemma}[Metrization]\label{lem:metric}
The function
\[
 D(F,F')=\inf_{F=F_0,\ldots,F_n=F'}
             \sum_{i=1}^n d(F_{i-1},F_i)^{1/3}
\]
is a separable metric on $S$, and
\begin{equation}\label{eq:metric-comparison}
 \tfrac12 d(F,F')^{1/3}\le D(F,F')\le d(F,F')^{1/3}.
\end{equation}
Thus convergence in $D$ is precisely convergence by matchings whose
errors tend to zero.
\end{lemma}

\begin{proof}
Compose an $a$-matching from $F_0$ to $F_1$ with a $b$-matching
from $F_1$ to $F_2$, where the composition is defined. Matched
distances are at most $a+b$. An unmatched loop is either originally
unmatched, or was matched to a loop unmatched in the second matching.
By~\eqref{eq:diam-lipschitz}, its diameter is then at most
$b+2a$; the reverse direction gives $a+2b$. Hence
\begin{equation}\label{eq:quasimetric}
 d_{02}\le d_{01}+d_{12}+\max(d_{01},d_{12})
 \le3\max(d_{01},d_{12}).
\end{equation}
Applying the first bound to three successive links gives
$d_{03}\le7\max(d_{01},d_{12},d_{23})$.

We also have $d(F,F')=0$ only if $F=F'$. To see this, fix a
nondegenerate loop $\ell$ of chordal diameter $a$ in either
collection. The loops of both collections of diameter greater than
$a/2$ form a finite family. Choose a matching error smaller than
$a/4$ and than every positive distance between distinct loop classes
in this finite family together with $\ell$. Each occurrence of
$\ell$ must then match an equal loop. Injectivity, in both
directions, makes its multiplicities agree. This works for every
loop. Symmetry of $d$ follows by reversing a matching.

Put $\psi=d^{1/3}$. The three-link bound gives
\[
 \psi(F_0,F_3)\le2\max_{1\le i\le3}\psi(F_{i-1},F_i).
\]
For any finite chain, write $a_i=\psi(F_{i-1},F_i)$ and
$s=\sum a_i$. We claim $\psi(F_0,F_n)\le2s$.
Induct on $n$. If $s=0$ the claim follows from separation. Otherwise
split the chain at a link $k+1$ such that
$\sum_{i\le k}a_i\le s/2$ and $\sum_{i\ge k+2}a_i<s/2$.
Induction bounds each of the two outer subchains by $s$, while the
middle link is at most $s$. The three-link bound proves the claim.
Taking the infimum over chains gives $\psi\le2D$. The reverse
inequality follows from the one-link chain. Symmetry, the triangle
inequality and separation for $D$ now follow directly.

For separability, choose a countable dense family of nondegenerate
loops. Given $F$ and $a>0$, retain its finitely many loops of diameter
greater than $a/3$, and approximate each within $a/3$ by a member of
that family. The resulting finite multiset admits an $a$-matching
with $F$. All such finite multisets form a countable dense subset.
\end{proof}

\subsection{Measurability and lattice drawings}

\begin{lemma}[Loop counts]\label{lem:counts}
If $B\subset\calL$ is Borel and
$\inf_{\gamma\in B}\diam_\chi\gamma>0$, then the finite count
$N_B(F)=\#(F\cap B)$, including multiplicities, is Borel on $S$.
For open $B$ it is lower semicontinuous. Winding about a point away
from a bounded loop is locally constant in the loop and point.
\end{lemma}

\begin{proof}
For open $B$, every finite list of loops in $F\cap B$ is eventually
matched to distinct loops of any convergent collection, all still
in $B$. This proves lower semicontinuity. To extend to Borel sets,
choose $b>0$ below the diameter bound and work in
$U=\{\diam_\chi>b/2\}$. All counts in $U$ are finite. The class
of subsets of $U$ having Borel counts is a Dynkin system: complements
use $N_{U\setminus B}=N_U-N_B$, and disjoint unions use increasing
limits of finite sums. It contains the open subsets of $U$, which
form a generating pi-system. The pi-lambda theorem proves the claim.
For winding, sufficiently close parametrizations and nearby points
are joined by straight-line homotopies avoiding each other, which
preserve the index up to the irrelevant reversal sign.
\end{proof}

If a loop meets $\cl B_R$ and has Euclidean diameter at least $a>0$,
then
\begin{equation}\label{eq:chordal-size}
 \diam_\chi\gamma\ge\frac{a}{1+(R+a/2)^2}.
\end{equation}
Indeed, start at a point of the loop in $\cl B_R$ and follow it to
a point at distance exactly $a/2$; these two points give the bound.
Thus Lemma~\ref{lem:counts} applies to the finite macroscopic
restrictions used in Section~\ref{sec:stability}. Maxima, minima,
winding conditions and their finite combinations are Borel there.
For a fixed lattice scale, $G_R,O_R^\pm,E_R^\pm$, their translated
versions, and equality of the two selected loops can also be written
using singleton counts for the finite set of eligible tile-drawn
lattice loops. This proves the measurability required in
Lemma~\ref{lem:type}. The event used to exclude loops through zero
is a count in an open set of loops meeting two specified open
regions, with a fixed positive diameter bound, and is Borel as well.

Here is also a direct check that the tile drawing does not change
the limiting law. On the product configuration space, the event
that every medial strand closes is Borel: it is the intersection
over strands of the union over finite boxes of closure within that
box. It has probability one for the critical plane measure. On
this event the map to the straight loop collection, or to any
redrawing determined by each loop's own pairings within a fixed
distance $b$, is continuous into $S$. To check continuity at a
configuration, fix a matching tolerance $a$. Every loop of chordal
diameter greater than $a$ must meet a bounded ball, since the
complement of $B_R$ has chordal diameter at most $4/R$. Finitely
many finite lattice loops meet that ball. Agreement on the finitely
many edges tracing these loops fixes all of them; all remaining
loops are small in chordal diameter. This supplies the matching.
After scaling by $R^{-1}$, the identity pairing between original
and redrawn loops gives
\[
 d(R^{-1}\Gamma^{\rm redraw},R^{-1}\Gamma^{\rm straight})
 \le2b/R,
 \qquad
 D(R^{-1}\Gamma^{\rm redraw},R^{-1}\Gamma^{\rm straight})
 \le(2b/R)^{1/3}.
\]
The deterministic error tends to zero. The portmanteau theorem,
applied to closed metric neighbourhoods, therefore transfers weak
convergence to the redrawn collection.

\begin{lemma}[Almost-sure representation of the plane limit]\label{lem:skorokhod}
For every $R_n\to\infty$, there is a coupling of FK configurations
$\omega_n$ with marginal law $\phi$ and a standard nested
whole-plane $\CLE_\kappa$ collection $\Gamma$ such that
\[
 D(R_n^{-1}\Gamma(\omega_n),\Gamma)\longrightarrow0
 \quad\text{almost surely}.
\]
All loops here may use the separated tile drawing of
Section~\ref{sec:random}.
\end{lemma}

\begin{proof}
The convergence theorem
\cite[Theorem 1.1(ii), Section 1.2]{openai-2026-223f} gives weak
convergence of Borel laws on the locally finite matching space to
the nested whole-plane CLE law. Lemma~\ref{lem:metric} realizes
that topology by the separable metric $D$, and the preceding
redrawing argument preserves the law of the limit. The Skorokhod
representation theorem for a metric space with separable limiting
support~\cite[Theorem 6.7]{billingsley} gives coupled loop
collections $\widetilde\Gamma_n,\Gamma$ with the stated convergence.
For each $n$, sample $\omega_n$ from the conditional FK law given
$R_n^{-1}\Gamma(\omega_n)=\widetilde\Gamma_n$. This extends the
coupling without changing its loop marginals. The configuration
marginal is $\phi$, and its loop collection agrees with the specified
one almost surely. A countable intersection gives
this agreement for every $n$ simultaneously. No colour variable
is inferred from convergence of the unoriented collection.
\end{proof}


\begin{thebibliography}{99}
\bibitem{billingsley}
P. Billingsley.
\newblock \emph{Convergence of Probability Measures}, second edition.
\newblock Wiley, 1999.

\bibitem{cdh-2026}
H.-B. Chen, H. Duminil-Copin, T. He, F. Jacopin, D. Krachun,
I. Manolescu and J. Xia.
\newblock Critical exponents for planar random-cluster model with
cluster-weight $q=4$.
\newblock Preprint, 2026.
\href{https://arxiv.org/abs/2605.30030v1}{arXiv:2605.30030v1}.

\bibitem{duminil-copin-manolescu-2022}
H. Duminil-Copin and I. Manolescu.
\newblock Planar random-cluster model: scaling relations.
\newblock \href{https://arxiv.org/abs/2011.15090v1}{arXiv:2011.15090v1}, 2020.

\bibitem{dst-2017}
H. Duminil-Copin, V. Sidoravicius and V. Tassion.
\newblock Continuity of the phase transition for planar random-cluster
and Potts models with $1\le q\le4$.
\newblock \href{https://arxiv.org/abs/1505.04159v1}{arXiv:1505.04159v1}, 2015.

\bibitem{dmt-2021}
H. Duminil-Copin, I. Manolescu and V. Tassion.
\newblock Planar random-cluster model: fractal properties of the critical phase.
\newblock \href{https://arxiv.org/abs/2007.14707v2}{arXiv:2007.14707v2}, 2021.

\bibitem{lwz-2025}
H. Liu, B. Wu and Z. Zhuang.
\newblock Mixing rate exponent of planar Fortuin--Kasteleyn percolation.
\newblock \emph{Communications in Mathematical Physics} 407,
article 174, 2026.
\newblock \href{https://doi.org/10.1007/s00220-026-05693-3}{doi:10.1007/s00220-026-05693-3};
\href{https://arxiv.org/abs/2502.09950v2}{arXiv:2502.09950v2}.

\bibitem{mww-2015}
J. Miller, S. S. Watson and D. B. Wilson.
\newblock The conformal loop ensemble nesting field.
\newblock \emph{Probability Theory and Related Fields}, 2015.
\newblock \href{https://doi.org/10.1007/s00440-014-0604-6}{doi:10.1007/s00440-014-0604-6};
\href{https://arxiv.org/abs/1401.0218v2}{arXiv:1401.0218v2}.

\bibitem{openai-2026-223f}
OpenAI.
\newblock Conformal Limits of Critical Square-Lattice Random-Cluster Interfaces.
\newblock Preprint, October 5, 2026.
\href{https://github.com/openai/math/blob/4eaee87/preprints/Conformal-Limits-of-Critical-Square-Lattice-Random-Cluster-Interfaces-October-5-2026/paper.pdf}{Preprint PDF}.

\bibitem{openai-2026-223b}
OpenAI.
\newblock Natural Occupation Measures for Critical Square-Lattice FK Interfaces.
\newblock Preprint, October 5, 2026.
\href{https://github.com/openai/math/blob/4eaee87/preprints/Natural-Occupation-Measures-for-Critical-Square-Lattice-FK-Interfaces-October-5-2026/natural-occupation-measures-critical-square-lattice-fk-interfaces.pdf}{Preprint PDF}.

\bibitem{ssw-2009}
O. Schramm, S. Sheffield and D. B. Wilson.
\newblock Conformal radii for conformal loop ensembles.
\newblock \emph{Communications in Mathematical Physics}, 2009.
\href{https://arxiv.org/abs/math/0611687v4}{arXiv:math/0611687v4}.
\bibitem{wu-2018}
H. Wu.
\newblock Polychromatic Arm Exponents for the Critical Planar FK-Ising Model.
\newblock Preprint version, 2018.
\href{https://arxiv.org/abs/1604.06639v4}{arXiv:1604.06639v4}.
\end{thebibliography}
\end{document}